\documentclass[11pt]{article}

\usepackage[T1]{fontenc}
\usepackage[utf8]{inputenc}
\usepackage{lmodern}
\usepackage{microtype}
\usepackage[a4paper,margin=30mm]{geometry}
\usepackage{amsmath,amssymb,amsthm,mathtools,needspace,array,booktabs,mathrsfs}
\usepackage{aliascnt}
\usepackage{xcolor}
\usepackage{hyperref}
\usepackage[nameinlink,capitalise,noabbrev]{cleveref}
\usepackage{fancyhdr}
\hypersetup{
 colorlinks=true,linkcolor=blue!45!black,citecolor=green!35!black,
 urlcolor=blue!55!black,
 pdftitle={Two-Point Gromov--Witten Nonvanishing on Rationally Connected Threefolds},
 pdfsubject={Genus-zero Gromov--Witten invariants and rationally connected threefolds},
 pdfkeywords={Gromov--Witten invariants, rational connectedness, quantum cohomology, blowups}
}
\newtheorem{theorem}{Theorem}[section]
\newaliascnt{proposition}{theorem}
\newtheorem{proposition}[proposition]{Proposition}
\aliascntresetthe{proposition}
\newaliascnt{lemma}{theorem}
\newtheorem{lemma}[lemma]{Lemma}
\aliascntresetthe{lemma}
\newaliascnt{corollary}{theorem}
\newtheorem{corollary}[corollary]{Corollary}
\aliascntresetthe{corollary}
\theoremstyle{definition}
\newaliascnt{definition}{theorem}

\aliascntresetthe{definition}
\newaliascnt{question}{theorem}
\newtheorem{question}[question]{Question}
\aliascntresetthe{question}
\crefname{question}{Question}{Questions}
\Crefname{question}{Question}{Questions}
\newaliascnt{example}{theorem}

\aliascntresetthe{example}
\theoremstyle{remark}
\newaliascnt{remark}{theorem}
\newtheorem{remark}[remark]{Remark}
\aliascntresetthe{remark}

\numberwithin{equation}{section}
\newcommand{\C}{\mathbb C}
\newcommand{\Q}{\mathbb Q}
\newcommand{\Z}{\mathbb Z}
\newcommand{\PP}{\mathbb P}
\newcommand{\K}{\mathbb K}

\newcommand{\cE}{\mathcal E}
\newcommand{\cO}{\mathcal O}
\newcommand{\cV}{\mathcal V}
\newcommand{\M}{\overline{\mathcal M}}

\newcommand{\ev}{\operatorname{ev}}
\newcommand{\im}{\operatorname{im}}
\newcommand{\pr}{\operatorname{pr}}
\newcommand{\diag}{\operatorname{diag}}

\newcommand{\id}{\mathrm{id}}
\newcommand{\vir}{\mathrm{vir}}

\newcommand{\inv}[1]{\left\langle #1\right\rangle}
\newcommand{\arx}[1]{\href{https://arxiv.org/abs/#1}{arXiv:#1}}

\title{Two-Point Gromov--Witten Nonvanishing on Rationally Connected Threefolds}
\author{Jingcao Wu\thanks{School of Mathematics, Shanghai University of Finance and Economics, Shanghai 200433, People's Republic of China. E-mail: \texttt{wujincao@shufe.edu.cn} (J. Wu); \texttt{2025213183@stu.sufe.edu.cn} (C. Zhou).}
\and
Chunhuizi Zhou\footnotemark[1]}
\date{}

\begin{document}
\maketitle

\begin{abstract}
We prove that every smooth complex projective rationally connected threefold admits a nonzero genus-zero Gromov--Witten invariant with two point insertions and only even primary insertions. The argument shows that the vanishing of all such invariants forces the existence of a constant totally isotropic ideal in big quantum cohomology. Using Iritani's decomposition theorem for the quantum connection of a blowup, we transport these ideals to suitable birational models. The minimal model program and positive enumerative counts on these models then give a contradiction.
\end{abstract}

\medskip
\noindent\textbf{2020 Mathematics Subject Classification.}
Primary 14N35, 14M22; Secondary 14E30, 53D45.

\noindent\textbf{Keywords.}
Rational connectedness; Gromov--Witten invariants; quantum cohomology;
blowups; minimal model program.

\section{Introduction}\label{sec:intro}
All varieties are defined over $\C$. We consider the following question concerning
rational curves and genus-zero Gromov--Witten invariants, which is closely related to
Koll\'ar's conjecture on the symplectic deformation invariance of rational connectedness
(cf. \cite[\S3.3]{Cascini} and \cite{Voisin,T}). For a smooth projective variety $X$,
write $p_X=[\mathrm{pt}]\in H^{2\dim X}(X,\Q)$ for the cohomology class of a point.

\begin{question}\label{q:main}
Let $X$ be a positive-dimensional smooth complex projective rationally connected
variety. Does there exist a nonzero effective curve class $\beta\in H_2(X,\Z)$ and
cohomology classes $\alpha_1,\ldots,\alpha_m\in H^*(X,\Q)$, with $m\geq0$, such that
\begin{equation}\label{eq:question}
 \inv{p_X,p_X,\alpha_1,\ldots,\alpha_m}_{0,\beta}^{X}\ne0?
\end{equation}
Here all insertions are primary.
\end{question}

The question may be viewed as the two-point analogue of the Gromov--Witten
characterization of uniruledness (see \cite[Theorem~3.7]{Cascini}). Rational
connectedness guarantees that two general points can be joined by a rational curve,
but this geometric property does not immediately give a nonzero virtual count.
Contributions of boundary strata and obstructed maps have to be taken into account.
Conversely, a nonzero invariant as in \eqref{eq:question} implies rational connectedness:
the two-point evaluation map from the corresponding space of stable maps must be
dominant, so two general points can be joined by a chain of rational curves. Such an
invariant also persists under symplectic deformation. Thus an affirmative answer to
\cref{q:main} would imply the symplectic deformation invariance of rational
connectedness for smooth projective varieties.

The question has been studied in a number of cases. In dimensions one and two,
the classification of rationally connected varieties and the enumerative theory of
rational surfaces give an affirmative answer (cf. \cite{Voisin,T}). For rational
homogeneous varieties $G/P$, Fulton--Woodward's description of the quantum product
of Schubert classes yields a nonzero invariant of the form \eqref{eq:question}
with $m=1$ \cite{FW}. More recently, Tausik proved the required nonvanishing for all
smooth projective toric varieties using Iritani's description of their big quantum
cohomology; in the Fano toric case three primary insertions suffice \cite{Tausik}.

In dimension three, Voisin \cite{Voisin} established symplectic deformation
invariance of rational connectedness for smooth Fano threefolds and rationally
connected threefolds with second Betti number at most two. Tian \cite{T} subsequently
proved the deformation invariance for all smooth projective rationally connected
threefolds, and established two-point nonvanishing for smooth Fano threefolds and
rationally connected threefolds with $b_2=2$. The former theorem does not by itself
supply the primary invariant in \cref{q:main}. Another important development is the
existence of very free curves in the smooth locus of terminal Fano threefolds,
proved by Jovinelly--Lehmann--Riedl \cite[Theorem~5.6]{JLR}. Together with Tian's
work, this gives symplectically rationally connected resolutions of terminal Fano
threefolds. The passage from such a birational model to an arbitrary smooth model
remains an essential issue for the two-point question.

The purpose of this paper is to give an affirmative answer to \cref{q:main} in
dimension three, without a Fano assumption or a restriction on the Picard number.

\begin{theorem}\label{main}
Let $X$ be a smooth complex projective rationally connected threefold. Then there
exist a nonzero effective integral curve class $\beta$ and even cohomology classes
$\alpha_1,\ldots,\alpha_m$, with $m\geq0$, such that
\[
 \inv{p_X,p_X,\alpha_1,\ldots,\alpha_m}^{X}_{0,\beta}\ne0.
\]
In particular, \cref{q:main} has an affirmative answer in dimension three.
\end{theorem}

We work with the even part of big quantum cohomology and with Novikov variables
indexed by numerical curve classes. The proof proceeds by contradiction. If all
primary invariants with two point insertions vanish, then the image of quantum
multiplication by $p_X$ is totally isotropic for the Poincar\'e pairing. The
three-dimensional cohomological grading and the divisor equation lead to a
structural dichotomy (\cref{rank,gcase}): either a two-dimensional constant
ideal is generated by the point class and a covering rational curve class, or
there is a nonzero square-zero divisor whose quantum multiplication is classical.
The key birational input is \cref{transport}, derived from Iritani's decomposition
of the quantum $D$-module of a blowup \cite[Theorem~5.18]{I}. It permits the transfer
of these constant ideals, rather than assuming birational invariance of the desired
Gromov--Witten nonvanishing. In the second case the divisor gives a restriction on
which centers can be blown up. We use the quotient associated with a covering family
of rational curves to choose the modifications accordingly.

The final contradiction is obtained on a smooth model of a Mori fiber space, using
positive enumerative counts. In particular, in the case of a fibration over the
plane we compare the threefold invariant with a sum of point invariants on a ruled
surface \eqref{surfacecount}. Since the Novikov variables record numerical classes,
it is necessary to control all integral lifts of a numerical degree, not just one
homology class; this is incorporated throughout the enumerative argument.

\section{Preliminaries on quantum cohomology}\label{sec:prelim}
We identify \(H^4(X,\C)\) with the complexified space of numerical curve
classes by Poincar\'e duality. Indeed \(H^2(X,\Q)\) is spanned by divisors
since \(H^2(X,\cO_X)=0\), and hard Lefschetz gives the corresponding
assertion in degree four. The kernel of the map from integral homology to
numerical degrees is torsion. Write \(d\) for a numerical degree and set
\begin{equation}\label{sum}
 [a_1,\ldots,a_n]^X_d
 =\sum_{\beta\mapsto d}\inv{a_1,\ldots,a_n}^{X}_{0,\beta}.
\end{equation}
We use the same convention for the rational surfaces below. Each sum is finite. We seek a
nonzero sum in \eqref{sum}, which suffices for \cref{main}. By multilinearity,
nonvanishing for complex insertions implies nonvanishing for rational insertions.
A single nonzero summand could cancel with other summands. This is why
\cref{sec:positive} checks the signs for all lifts.

Let \(\Lambda\) be the Novikov ring over \(\C\) of effective numerical
degrees, completed by ample degree. Bounded ample degree contains only
finitely many such lattice points. Write \(V=H^{\rm even}(X,\C)\),
\(\eta(a,b)=\int_X ab\), \(p=p_X\), and \(\rho=b_2(X)\). We use all even
parameters \(\tau=\sum_i\tau_i\phi_i\) and the primary product defined by
\[
 \eta(C_a b,c)=
 \sum_{d,n}\frac{Q^d}{n!}[a,b,c,\tau,\ldots,\tau]^X_d,\qquad
 C_a b=a\star_\tau b,\qquad P=C_p .
\]
Here \(n\) counts the copies of \(\tau\). Divisor, unit and splitting
identities survive the change of coefficients. In the splitting formula
with even exterior insertions a pair of odd node classes gives zero by
parity. We use the usual genus-zero identities as in \cite{FP,I}.
Put \(\theta_D Q^d=(D\cdot d)Q^d\) for a divisor \(D\). In particular
\(\partial_D C_a=\theta_D C_a\) for constant \(a\). Potentiality gives
\(\partial_a C_b=\partial_b C_a\).

A \emph{constant ideal} means a complex subspace \(I\subset V\) preserved
coefficientwise by every \(C_a\). If \(I\) is totally isotropic then
\(I\star I=0\), since \(\eta(u\star v,x)=\eta(u,v\star x)\).
More generally \(I\star I^\perp=0\). The condition
\begin{equation}\label{zero}
                         p\star_\tau p=0
\end{equation}
is equivalent to vanishing of all positive-degree sums \eqref{sum}
with two point insertions and any further even insertions. For two marks
alone add an ample divisor. The degree-zero product \(p\cup p\) vanishes.

\section{The image of point multiplication}\label{sec:algebra}
Throughout this section and the next, assume \eqref{zero}. Extend scalars to \(\K=\operatorname{Frac}(\Lambda[[\tau]])\), indicating
this by a subscript \(\K\) when useful. Write
\[
 W=\im P,\qquad K=\ker P,\qquad
 F_+=\sum_{d\ne0,n\ge0}\frac{Q^d}{n!}[\tau,\ldots,\tau]^X_d,\qquad
 \partial_p F_+=\sum_{d\ne0}Q^d f_d(\tau).
\]
Let \(U\subset H^4(X,\C)\) be the span of the degrees with \(f_d\ne0\)
\emph{after} the summation in \eqref{sum}. Set
\(s=\dim U\), \(D_0=\{D\in H^2(X,\C):D\cdot U=0\}\).

\begin{lemma}\label{minimal}
The class of a free rational curve of minimum degree for a fixed very ample
polarization \(A\) belongs to \(U\). In particular \(s\ge1\).
\end{lemma}
\begin{proof}
A rational curve through a very general point is free on normalization.
For a minimal free class \(d\), any stable map of numerical degree \(d\)
through such a point has one nonconstant component, birational onto its
image. Otherwise the component through the point, or the normalization of
its image, would give a free curve of smaller degree. This applies to all
integral lifts. With one marked point the family through the point is
proper of dimension \(c_1(X)\cdot d-2\) and unobstructed.
The incidence divisor of curves meeting a general codimension-two linear
section is the hyperplane class of the Chow embedding. The map to cycles
has finite fibers here, since normalization and the preimage of the marked
point give only finitely many choices. Thus cutting by as many general
incidences as the dimension gives a positive degree. General incidences
have distinct marked preimages and avoid the fixed point. Equivalently this
is the minimal-curve argument of \cite[Theorem 3.5]{TG} with insertions
\(p,A^2,\ldots,A^2\). Every lift contributes nonnegatively.
\end{proof}

\begin{lemma}\label{maxiso}
Under \eqref{zero} one has
\[
 W+(D_0)_{\K}=(\C p\oplus U\oplus D_0)_{\K}.
\]
Moreover, if \(G=\{g\in D_0:g\cup D_0=0\}\), then
\begin{equation}\label{contain}
 W\subseteq(\C p\oplus U\oplus G)_{\K},\qquad \dim G\le1 .
\end{equation}
\end{lemma}
\begin{proof}
Associativity and self-adjointness give \(P^2=0\), \(W\subseteq K=W^\perp\).
Both \(W\) and \(K\) are ideals over \(\K\). Also \(P1=p\).
By the divisor equation \(P D_0=0\), and for divisors \(A,B\),
\begin{equation}\label{hessian}
 \eta(PA,B)=\sum_{d\ne0}Q^d f_d(\tau)(A\cdot d)(B\cdot d).
\end{equation}
This form has rank \(s\). To see this, order the degrees by a real ample
class \(\omega\) injective on the numerical lattice. Select \(d_1,\ldots,d_s\)
by taking successively the first degree independent of the preceding
ones. The \(j\)-th ordered element of any other basis in the support has
weight at least \(\omega\cdot d_j\), with strict inequality for some \(j\).
In the Cauchy--Binet expansion on \(H^2/D_0\), this unique least-weight
basis contributes a nonzero squared determinant times \(\prod_j f_{d_j}\).
The expansion is locally finite. As \(W\perp D_0\), the projection of
\(W\) to \(H^4\) is precisely \(U_{\K}\).

Put \(J=W+(D_0)_{\K}\). It is totally isotropic and has dimension at least
\(1+s+(\rho-s)=\rho+1\) by projecting to \(H^4\) and using \(p\in W\).
Thus \(J=J^\perp\) since \(\dim V=2\rho+2\).
Write \(P_a=\partial_aP\). Symmetry gives \((\partial_pP)a=P_a p=0\).
Differentiating \([P,C_a]=0\) along \(p\) and \(P^2=0\) along \(a\) yields
\[
 [P,P_a]=0,\qquad PP_a+P_aP=0,\qquad
 \im P_a\subset K\cap(D_0)_{\K}^\perp=J .
\]
The last inclusion also uses \(P_aD_0=0\).

Consequently \(J\) is stable under parameter derivatives and all \(\theta_D\).
In a Grassmannian chart normalize a frame to have an identity minor.
Differentiated columns lie in \(J\) and have zero entries on that minor,
so the chart entries are joint constants. These constants are \(\C\).
Indeed embed the Novikov ring by \(Q^d\mapsto u^{\omega\cdot d}\) in
the Hahn field with real exponents, then adjoin the parameters as
iterated Laurent series. Parameter derivatives remove all parameter
dependence, and \(\theta_\omega\) kills only exponent zero.

For \(\phi_i\in H^{2e_i}\), set \(R|_{H^{2j}}=j\,\id\) and
\(\mathcal D=\theta_{c_1(X)}+\sum_i(1-e_i)\tau_i\partial_{\tau_i}\).
The dimension axiom reads
\[
                       \mathcal D P+[R,P]=3P.
\]
Hence \(R(J)\subset J\). Since \(J\subset p^\perp\), its projection to
\(H^4\), dimension and grading give the asserted description of \(J\).

For \(D\in D_0\) we have \(C_DP=0\). Every degree of \(P\) lies in \(U\),
including degree zero, and all positive degrees of \(C_D\) lie outside
\(U\) by the divisor equation. Retaining the degrees in \(U\) gives
\((D\cup)P=0\). This proves the containment in \eqref{contain}.
Finally \(G\) is defined over \(\Q\) and its real form is totally isotropic
for \((x,y)\mapsto\int_X Axy\), of signature \((1,\rho-1)\) for \(A\)
ample. Thus \(\dim G\le1\).
\end{proof}

\section{Two possible constant ideals}\label{sec:rank}
We separate the cases according to the \(H^2\)-projection of \(W\). A
constant subspace that is an ideal after scalar extension to \(\K\) is an
ideal coefficientwise, by testing its defining linear equations. All
specializations below are taken on the original multiplication matrices.

\begin{proposition}\label{rank}
If \(\pr_{H^2}W=0\), then \(s=1\). For the class \(c\) of a minimal
free curve as in \cref{minimal}, the space
\(I=\C p\oplus\C c\) is a constant totally isotropic ideal.
\end{proposition}
\begin{proof}
The projection and dimension statements in \cref{maxiso} give
\[
 W=(\C p\oplus U)_{\K},\qquad
 K=(D_0\oplus H^4(X,\C)\oplus\C p)_{\K}.
\]
For each constant \(a\in K\), potentiality gives
\((\partial_aP)b=(\partial_bP)a=0\). The unit direction also kills \(P\).
Thus \(P\) depends only on the divisorial parameters. For \(A\) ample,
comparison in \eqref{hessian} at \(B=A\) and the divisor equation give
\(f_d(\tau)=n_d\exp(\tau_{\rm div}\cdot d)\) with \(n_d=f_d(0)\).
The specialization \(\tau=0\) preserves the support, and \eqref{hessian}
still has rank \(s\).

\smallskip
\noindent\emph{The quotient product.}
Work at \(\tau=0\) over the fraction field of \(\Lambda\).
Modulo the constant kernel subspace above, the algebra is
\(\C 1\oplus L\) after scalar extension, with \(L=H^2(X,\C)/D_0\).
For \(x,y\in L\) write \(xy=h(x,y)1+B(x,y)\). Here \(h\) is nondegenerate
since \(h(x,y)=\eta(Px,y)\). The dimension axiom and the divisor
equation give
\begin{equation}\label{small}
 h=\sum_{c_1\cdot d=2}n_d Q^d d^{\otimes2},\qquad
 B=\sum_{c_1\cdot e=1}Q^e v_e\,e^{\otimes2},\qquad v_e\in L ,
\end{equation}
where \(c_1=c_1(X)\). The classical product of two divisors maps to
zero in the quotient. For the second sum, first compute with divisors on
\(X\). The coefficient \(v_e\) is obtained from the one-mark functional
on \(H^4\) by duality and projection. If \(v_e\ne0\), the identity
\(B(D,A)=0\) for \(D\in D_0\) and \(A\) ample implies \(e(D)=0\).
Thus each retained exponent acts on \(L\), and \(\theta_x\) is well
defined on the coefficient field generated by these supports. Equivalently
one may always use fixed linear lifts of elements of \(L\).

Let \(B_x=B(x,-)\), \(\Gamma_x=h^{-1}\theta_x h\), and let
\(H\) be the image of \(c_1\) in \(L\). The unit coefficient of the
product defines an invariant pairing with matrix \(M=\diag(1,h)\).
The matrix of multiplication by \(x\) is
\[
 T_x=\begin{pmatrix}0&h(x,-)\\x&B_x\end{pmatrix},
 \qquad MT_x=T_x^{\mathsf t}M.
\]
Apply \(\theta_y\) to the second identity and subtract the expression
with \(x,y\) exchanged. By \eqref{small},
\(\theta_yT_x=\theta_xT_y\). Multiplying on the left by \(M^{-1}\)
and taking the lower right block gives
\[
 [\Gamma_y,B_x]=[\Gamma_x,B_y].
\]
Since \(\Gamma_H=2\id\) and \(\Gamma_xH=2x\) by \eqref{small},
\(\Gamma_x\) commutes with \(B_H\). With \(w=B(H,H)\) we get
\begin{equation}\label{eqw}
 \Gamma_x w=2 B_H x=2\theta_x w .
\end{equation}

\noindent\emph{The lowest terms.}
In coordinates dual to the ordered basis \(d_1,\ldots,d_s\) used in
\cref{maxiso}, set \(D_*=\diag(n_{d_j}Q^{d_j})\).
An unselected \(d\) in the support of \(h\) with nonzero \(j\)-th coordinate has strictly
larger weight than \(d_j\). Indeed, when \(d\) was skipped it was already
in the span of the previously selected degrees. Thus
\[
 D_*^{-1}h=\id+O_{>0},\qquad
 \Gamma_x=(D_*^{-1}h)^{-1}D_*^{-1}\theta_x h
 =\diag\big(d_j(x)\big)+O_{>0},
\]
where every entry of \(O_{>0}\) has strictly positive valuation for
\(\omega\). If \(B\ne0\) let \(e_0\) be its least exponent. The same
exponent occurs first in \(w\), as \(e(H)=1\) throughout the second sum.
The \(j\)-th component of the leading coefficient of \(w\) is nonzero
for some \(j\). Equation~\eqref{eqw} then gives \(2e_0=d_j\) on \(L\),
hence on all divisors.

Suppose \(s\ge2\). Commutativity of the multiplication operators gives
\begin{equation}\label{comm}
 [B_x,B_y]=y\otimes h(x,-)-x\otimes h(y,-).
\end{equation}
Choose \(d_1(x)=1\) and a nonzero \(y\in\ker d_1\).
The right side has valuation \(\omega\cdot d_1\).
If \(B=0\) this is impossible. Otherwise the two coefficients at \(e_0\)
in \(B_x,B_y\) are multiples of \(v_{e_0}\otimes e_0\), so the
commutator has valuation strictly greater than
\(2\omega\cdot e_0=\omega\cdot d_j\ge\omega\cdot d_1\).
This contradicts \eqref{comm}. We obtain \(s=1\), and the claimed
ideal follows from \cref{minimal}.
\end{proof}

\begin{proposition}\label{gcase}
If \(\pr_{H^2} W\ne0\), there exists a nonzero rational divisor \(g\)
with \(g^2=0\), \(g\cdot U=0\) and \(C_g=L_g\), where \(L_g\) is
classical cup product by \(g\). In particular \(I_g=\im L_g\) is a
constant totally isotropic ideal containing \(p\).
\end{proposition}
\begin{proof}
Choose a rational generator \(g\) of \(G\) from \eqref{contain}.
Write \(S=\C p\oplus U\oplus\C g\). Both \(W\) and all \(\im P_a\)
lie in \(S_{\K}\), and \(W\) has codimension at most one there.
We claim
\[
                    g\in W+\sum_a\im P_a .
\]
Otherwise the sum would equal \(W\), which would be stable under every
parameter derivative and every \(\theta_D\). The frame and grading
argument of \cref{maxiso} would make \(W\) constant and graded.
Gradedness would put the nonzero degree-two projection inside \(W\).
This projection is the line \(\K g\), contradicting \(g\notin W\).

Use a superscript \((b)\) for the terms of degree \(d\) with \(g\cdot d=b\).
The grouping is coefficientwise and requires no positivity of \(g\).
We have \(P=P^{(0)}\) and \(C_gP=0\). For \(b\ne0\) it follows that
\[
 C_g^{(b)}P=0,\quad [C_a^{(b)},P]=0,\quad
 \partial_a C_g^{(b)}=b C_a^{(b)},\quad
 C_g^{(b)}P_a=-b C_a^{(b)}P .
\]
The claim gives \(C_g^{(b)}g\in W\). As \(g\perp W\), three applications
of the divisor equation imply
\[
               0=\eta(C_g^{(b)}g,g)=b^3 F_+^{(b)} .
\]
At \(b=0\) all positive-degree corrections to \(C_g\) vanish by the
divisor equation. Thus \(C_g=L_g\). Its image is an ideal by
associativity, isotropic by self-adjointness and \(L_g^2=0\), and
contains \(p\) by Poincar\'e duality.
\end{proof}

\section{Transport through a blowup}\label{sec:blowup}
The following consequence of the quantum connection is the precise
transport statement used here. The condition on the restriction to
the center will be verified separately for each application.

\begin{proposition}\label{transport}
Let \(\pi:Y=\operatorname{Bl}_Z X\to X\) be the blowup of a smooth
projective rationally connected threefold in a connected smooth center
\(i:Z\hookrightarrow X\) of codimension \(k\ge2\). Use even parameters
and the sums \eqref{sum}. For a complex subspace \(I\subset V_X\)
with \(i^*I=0\),
\[
 I\ \text{is a constant ideal on }X
 \quad\Longleftrightarrow\quad
 \pi^*I\ \text{is a constant ideal on }Y .
\]
\end{proposition}
\begin{proof}
Let \(E\) denote the exceptional divisor. We record the relevant features
of Iritani's Theorem 5.18 and formulas (5.38)--(5.47) in \cite{I}.
Use \(Q\) for degrees on \(X\), \(q\) for an exceptional line and
\(\widetilde\tau\) for the parameters on \(Y\). The change of monomials is
\begin{equation}\label{change}
          Q_Y^{\tilde d}\longmapsto Q^{\pi_*\tilde d}q^{-E\cdot\tilde d}.
\end{equation}
Over the graded Laurent extension in that theorem there is an invertible
map \(T\) of modules with connection from the \(Y\) module to the sum
of the \(X\) module and \(k-1\) center modules, with pulled-back
parameters \(\tau,\sigma_j\). Both \(T\) and \(T^{-1}\) are regular in
\(z\). Set all odd source parameters to zero, keeping the full cohomology
as module fibers. Odd target parameters then vanish, and the shifted
even coordinates \((\tau-\tau^\circ,\sigma_j-\sigma_j^\circ)_j\)
are independent by the inverse parameter map of \cite[\S5.8.2]{I}.
Here a circle means evaluation at \(Q=\widetilde\tau=0\) with \(q\) retained.
Only even parameter directions and Novikov directions will be used.

We first use \eqref{change} on the graded completions of \cite[\S2.2]{I}.
Pass to numerical base degrees by summing the finitely many torsion
lifts. The formulas and inverse identities persist under this base change.
Indeed \((\pi_*,-E\cdot)\) separates numerical degrees by the blowup
formula for divisors, and
\[
 c_1(Y)\cdot\tilde d=c_1(X)\cdot\pi_*\tilde d-(k-1)E\cdot\tilde d .
\]
For a fixed base degree, matrix entry and parameter monomial, homogeneity
of a multiplication matrix fixes the exceptional exponent. In particular
one can recover these coefficients on \(Y\). An arbitrary ungraded
series in positive exceptional powers need not admit \eqref{change}.
For the calculations after the graded extension we can work inside
\(\C((q^{-1/m}))[[z,Q,\widetilde\tau]]\) for a suitable \(m>0\), with
\(Q\) completed by ample degree.

\smallskip
\noindent\emph{Initial value.}
We need the exact identity
\begin{equation}\label{initial}
          T^\circ(\pi^*v)=(v,0,\ldots,0)\qquad (i^*v=0).
\end{equation}
At the indicated origin, \(E\star\pi^*v=0\). Classically this follows
by restriction, and all nonconstant maps of pure exceptional degree
evaluate in \(E\). Thus \(\pi^*v\) is horizontal for \(z\nabla_{q\partial_q}\).
By \cite[(5.41)--(5.43)]{I} its \(X\) component \(f\) satisfies
\[
 z\theta_q f+(\theta_q\tau^\circ)\cup f=0,\qquad
 \theta_q=q\partial_q .
\]
Here the target products are classical since \(Q=0\). A positive curve
degree on \(Z\) has positive pushforward on \(X\).
By \cite[(5.45)]{I}, \(\tau^\circ\in q^{-1}i_*H^*(Z)[[q^{-1}]]\),
so \(\tau^\circ\cup v=0\). The constant term of \(f\) is \(v\) and
\(f=v+O(q^{-1})\) by Theorem 5.18(4). Comparing successive powers of
\(q^{-1}\) gives \(f=v\). In a center block the term of highest \(q\)
power in the connection matrix is a nonzero scalar times
\(q^{1/(k-1)}\id\), by (5.43) and Theorem 5.18(6). The derivative and
the normal bundle term have lower order. A nonzero Laurent solution
would contradict its own highest coefficient. This proves \eqref{initial}.

\smallskip
\noindent\emph{Constancy of the transported submodule.}
Compare \(I\oplus0\) in the direct sum and \(\pi^*I\) on \(Y\).
Suppose either is known to be an ideal in its indicated factor. It is
then preserved by the corresponding connections in the directions
used below, including the derivatives of the parameter maps on the direct
sum side. Transport it by \(T\) or \(T^{-1}\) as appropriate. In a
constant splitting on the receiving side with the desired subspace first,
\eqref{initial} makes the image the graph of a matrix \(M\) regular
at \(z=0\), with \(M^\circ=0\). For any of the receiving connections
\(z\partial+C\), its invariance reads
\begin{equation}\label{riccati}
 z\partial M+C_{21}+C_{22}M-MC_{11}-MC_{12}M=0.
\end{equation}
All \(C_{ij}\) are independent of \(z\).

First set \(\widetilde\tau=0\), and use \(\partial=\theta_A\) for an
ample divisor on \(X\). At \(Q=0\) the matrix \(C^\circ\) is classical
cup product by \(\pi^*A\) on \(Y\), or by \(A\) and \(i^*A\) on the
respective target blocks. The pure exceptional corrections on \(Y\)
vanish by the divisor equation. Derivatives of the parameter maps in
this direction vanish at \(Q=0\). By \eqref{riccati},
\(C_{21}^\circ=0\). Both diagonal blocks are therefore nilpotent, as
restriction and quotient of a nilpotent operator.

Induct over positive base degree in increasing ample degree. If the
lower coefficients of \(M\) vanish, the equation at degree \(d\) is
\[
 \big(z(A\cdot d)\id+\mathcal N\big)M_d=-C_{21,d},\qquad
 \mathcal N(B)=C_{22}^\circ B-BC_{11}^\circ.
\]
The two summands defining \(\mathcal N\) commute and are nilpotent.
The inverse on the left is a finite sum of strictly negative powers
of \(z\). Since the right side is independent of \(z\) and \(M_d\)
is regular, \(M_d=C_{21,d}=0\).

Now \(M|_{\widetilde\tau=0}=0\) for every \(Q\). If its first nonzero
parameter degree were \(l>0\), equation~\eqref{riccati} for the
\(i\)-th parameter at degree \(l-1\) would give
\[
 z\partial_i M_l=-(C_{i,21})_{l-1}.
\]
The two sides have disjoint \(z\)-supports. All partial derivatives of
\(M_l\) would vanish, which is impossible. Thus the transported submodule
is constant and all receiving parameter matrices preserve it.

On the \(Y\) side recover the original coefficients using \eqref{change}.
On the direct sum side use the independent shifted parameters to vary
only the \(X\) factor. The resulting invariance concerns \(C_a^X\) at
\(\tau^\circ+t\) for every even \(a\). Taking the coefficient of \(q^0\)
in this block recovers \(C_a^X(t)\), since \(\tau^\circ=O(q^{-1})\).
This proves both implications.
\end{proof}

\begin{corollary}\label{weak}
The existence of a constant ideal \(\C p\oplus\C c\) with \(c\) the
class of an irreducible free rational curve is a birational property
among smooth projective rationally connected threefolds.
\end{corollary}
\begin{proof}
On blowing up, both classes restrict to zero on the center for dimensional
reasons. A general member of the full free deformation family misses a
fixed codimension-two locus, by smoothness of evaluation. Its transform
represents \(\pi^*c\) and remains free.

Conversely suppose \(I=\C p_Y\oplus\C c\) is such an ideal on \(Y\).
It is isotropic by degree. Let \(\ell\) be an exceptional line.
For a point center,
\[
       [c,c,E]^Y_\ell=-(c\cdot E)^2 .
\]
Indeed the two-mark evaluation of lines in \(E=\PP^2\) has degree one
onto \(E\times E\) and \(E\cdot\ell=-1\). For a curve center take
\(D=E-\frac{c\cdot E}{c\cdot\pi^*A}\pi^*A\) with \(A\) ample. The
denominator is positive since deformations of \(c\) cover \(Y\).
Then \(D\in I^\perp\) and
\[
            [c,D,D]^Y_\ell=(D\cdot\ell)^2[c]^Y_\ell=c\cdot E .
\]
The one-mark space of fiber lines is \(E\). In both calculations the
normal line of \(E\) restricts to \(\cO(-1)\), giving no obstruction.
All maps of this numerical degree lie in exceptional fibers.
In the first invariant the two copies of \(c\) lie in \(I\subset I^\perp\).
In the second we have \(c\in I\) and \(D\in I^\perp\). Both vanish by \(I\star I^\perp=0\).

It follows that \(c\cdot E=0\). Since \(H^4(Y)=\pi^*H^4(X)\oplus\C[\ell]\)
we have \(c=\pi^*c_X\), and a general free representative misses \(E\).
Its image is free. Apply \cref{transport} in reverse.
Weak factorization \cite[Theorem 0.1.1]{AKMW} now proves the assertion.
Disjoint centers may be treated one connected component at a time.
\end{proof}

\section{Positive counts in numerical degrees}\label{sec:positive}
We show that the models needed below carry a \emph{positive} sum
\eqref{sum} with two point insertions and only even primary constraints.
Call this property \(\mathcal P\). The first case gives a direct formula
for the contribution of all lifts. We use the convention that a superscript
in parentheses inside a correlator indicates repeated insertions.

\subsection{Fibrations over the plane}
\begin{proposition}\label{plane}
Let \(f:Y\to\PP^2\) be a surjective morphism from a smooth projective
threefold with general fiber \(\PP^1\). Then \(Y\) has \(\mathcal P\).
\end{proposition}
\begin{proof}
Put \(L=f^*\cO_{\PP^2}(1)\), identifying line bundles with first Chern
classes in products. For a general line let \(i:S\hookrightarrow Y\) be
its inverse image. The surface \(S\) is smooth by Bertini and connected
by Stein factorization. It is a ruled surface up to blowups, since the
generic conic over \(\C(\PP^1)\) has a rational point. Denote the fiber
class on \(S\) by \(F\). For a very ample \(A\) on \(Y\) put
\[
        a=\int_Y LA^2,\qquad b_0=\int_Y L^2A=A\cdot i_* F .
\]
Both numbers are positive. For a numerical class \(d\) with \(L\cdot d=1\)
and \(m=c_1(Y)\cdot d-4\ge0\) we claim
\begin{equation}\label{surfacecount}
 [p_Y,p_Y,(A^2)^{(m)}]^Y_d
  =a^m\!\!\sum_{\alpha\,:\, i_*\alpha\equiv d}
                   \inv{p_S^{(m+2)}}^S_{0,\alpha}.
\end{equation}
On the right \(\alpha\) ranges over effective integral classes.
There are finitely many because the \(i^*A\)-degree is fixed.

\smallskip
\noindent\emph{Virtual comparison.}
First fix an integral lift \(\beta\) of \(d\). On
\(\M_{0,m+2}(Y,\beta)\), with universal curve \(\pi\) and map \(u\),
the bundle \(\cE=\pi_*u^*L\) has rank two and \(R^1\pi_*u^*L=0\).
The projection to \(\PP^2\) has one component mapping isomorphically
to a line and all other components contracted. Hence the three plane
linear forms generate \(\cE\) on each stable map. Their kernel is a
line subbundle, defining a morphism to the dual plane. For its hyperplane
class \(h\) pulled back to the moduli stack we have
\[
                   c_1(\cE)=h,\quad c_2(\cE)=h^2,\quad h^3=0.
\]
The quotient \(\cE\to\ev_j^*L\) is surjective even on contracted tails.
Writing \(L_j=\ev_j^*c_1(L)\), the kernel line gives
\(L_j^2=h L_j-h^2\). Consequently, on the entire moduli stack,
\begin{equation}\label{incidence}
                     L_1^2L_2^2=c_2(\cE)L_1L_2 .
\end{equation}
The genus-zero convex bundle virtual class formula
\cite[\S2.2]{Co} gives, with \(j_\alpha\) induced by \(i\),
\[
 c_2(\cE)\cap[\M_{0,m+2}(Y,\beta)]^\vir
 =\sum_{i_*\alpha=\beta}(j_\alpha)_*
                  [\M_{0,m+2}(S,\alpha)]^\vir .
\]
Indeed \(L\) is globally generated and the section cutting out \(S\)
is regular. Use \(p_Y=L^2 A/b_0\) in the first two marks, apply
\eqref{incidence}, then restrict \(LA\) and \(A^2\) to \(S\).
They become \(b_0 p_S\) and \(a p_S\), respectively. The two factors
of \(b_0\) cancel. Summing over lifts gives \eqref{surfacecount}.
Adjunction gives \(c_1(S)\cdot\alpha=m+3\), so the point count on the
surface has exactly the expected dimension.

\smallskip
\noindent\emph{Positivity of the surface invariants.}
Contract vertical exceptional curves on \(S\) to reach a Hirzebruch
surface \(\mathbb F_r\). Write \(N\) for the number of blowups, \(C_0\)
for a section with square \(-r\), and \(F\) also for a ruling fiber.
Choose \(b\) sufficiently large and take \(\alpha_0\) to be the total
pullback of \(C_0+bF\). Set \(d=i_*\alpha_0\) numerically. Then
\[
              t=m+2=2b-r+1>r+N-1,\qquad t\ge2 .
\]
We may compute the surface invariants after deforming the \(N\) centers
to points of distinct fibers, as in the ruled surface method of
\cite[\S5]{T}. To see that this also covers infinitely near centers,
start with \(U_0=\mathbb F_r\) over a point \(T_0\).
Given \(U_j\to T_j\), use \(T_{j+1}=U_j\) as the next base and blow up
\(U_j\times_{T_j}U_j\) along its diagonal over the second factor.
These smooth projective families have irreducible bases, and the locus of
distinct fibers is nonempty open. The pullbacks and total exceptional
classes mark the cohomology throughout. Deformation invariance applies
separately to the finitely many classes in \eqref{surfacecount}.
No deformation of \(i\) is needed.

Every contributing map has \(F\cdot\alpha=1\). It has one section \(D\)
and a possibly empty vertical part. On the deformed surface every
irreducible vertical curve has anticanonical degree one or two. Choose
\(t\) very general points in distinct smooth fibers. If \(k\) of them
are off \(D\), the vertical part must include at least \(k\) distinct
smooth fibers. Thus
\begin{equation}\label{vertical}
                       -K_S\cdot D\le t+1-2k .
\end{equation}
Here \(S\) denotes the deformed surface. If \(k<t\), the dimension of
the family of such sections is at most
\(h^0(N_{D/S})=\max(0,-K_S\cdot D-1)\) by adjunction.
Passing through \(t-k\) very general points requires at least \(t-k\)
parameters. Inequality~\eqref{vertical} forces \(k=0\) and equality of
\(-K_S\cdot D\) with \(t+1\), leaving no vertical component.

If \(k=t\), the image of \(D\) on \(\mathbb F_r\) is a section of class
\(C_0+eF\) with \(e\ge0\). It has multiplicity at most one at each
center. Hence \(-K_S\cdot D\ge2-r-N>1-t\), contradicting
\eqref{vertical}. This also excludes a map carrying every constraint
on vertical tails.

The surviving maps are embedded sections. Distinct marked images rule
out stable contracted trees attached to a single section. Its normal
bundle is \(\cO_{\PP^1}(t-1)\), so evaluation at the \(t\) marks is
transverse and every contribution is \(+1\). For \(b\) large the very
ample system \(|C_0+bF|\) has dimension \(2b-r+1=t\).
A general member is a smooth section avoiding the centers. Through \(t\)
general points there is exactly one member, since their images in the
embedding span a hyperplane. The bad members form a proper closed
subset and cannot contain \(t\) very general points. This gives a positive
summand at \(\alpha_0\), proving the proposition.
\end{proof}

\subsection{Del Pezzo fibrations and terminal Fano threefolds}
\begin{proposition}\label{dp}
Let \(M\to\PP^1\) be a Mori fiber space with terminal
\(\Q\)-factorial threefold total space and general fiber a del Pezzo
surface. Let \(Y\to M\) be a projective resolution isomorphic over the
smooth locus. Then \(Y\), and every smooth projective threefold with a
birational morphism to \(Y\), has \(\mathcal P\).
\end{proposition}
\begin{proof}
We use Tian's enumerative section theorem \cite[Theorem 4.1 and its
proof]{T}, in the form \cite[Theorem 3.1 and Remark 3.2]{TG}.
The resolution is an isomorphism near a general fiber. The chosen
constraints consist of at least two general points and, when necessary,
general moving curves in distinct general fibers. The count contains
a contributing section. The numerical refinement in Remark 3.2 is
essential here. The exclusion of reducible curves uses the intersection
numbers with \(K_Y\), the discrepancy divisor \(K_Y-\pi^*K_M\) for
\(\pi:Y\to M\), and a chosen ample divisor. All three are fixed for
every integral lift of the chosen numerical degree.

Thus every map meeting the general constraints has image an irreducible
section, of multiplicity one by its base degree. The constraints lie over
distinct base values, excluding contracted tails. Such sections are
free as they pass through a very general point. Their moduli are smooth
of the expected dimension there, and general incidence gives positive
local multiplicities. For the curve constraints one varies both the
fiber and the ample member in it, so the incidence has the required
codimension. In particular all lifts contribute nonnegatively.

For a birational morphism \(W'\to Y\) between smooth projective
threefolds, the non-isomorphism locus on \(Y\) has codimension at least
two. The constrained free sections can all be chosen to avoid it.
Indeed, one additional marked point mapping to this locus adds one
parameter and imposes at least two conditions by smoothness of evaluation
on the free locus. Imposing the original independent general constraints
then gives negative expected dimension for this incidence. This argument
applies simultaneously to all lifts, which form a bounded family.
The representatives of the constraints themselves may also avoid the
locus. Pull them back and take the numerical class of a lifted contributing
section. Any constrained stable map of that numerical class projects to
one of the sections just considered. An exceptional tail would force the
section to meet the excluded locus. Hence all contributions occur on the
isomorphism locus and are positive, as in \cite[Lemma 3.3]{TG}.
\end{proof}

\begin{proposition}\label{fano}
A terminal \(\Q\)-factorial Fano threefold \(M\) has a smooth projective
resolution with property \(\mathcal P\).
\end{proposition}
\begin{proof}
By \cite[Theorem 5.6]{JLR} the smooth locus contains a very free curve.
The deformations of such a curve connect a general pair of points there.
Apply \cite[Theorem 6.5]{T} to obtain an embedded curve in the smooth
locus with normal bundle \(\cO(k-1)^{\oplus 2}\), \(k\ge2\).
On a projective log resolution \(\pi:Y\to M\) isomorphic over the smooth
locus, take its numerical class \(d\) and \(k\) very general point
constraints. The lifted curve has anticanonical degree \(2k\).
The \(k\)-point evaluation is \'etale at a marking by distinct points
on it, since \(H^0\) and \(H^1\) of the normal bundle twisted down by
these \(k\) marks vanish. The image of evaluation therefore contains a
dense open of \(Y^k\). Deformations of the curve contribute positively
for very general point constraints.

Consider any constrained map of numerical degree \(d\) and project it
to \(M\). Assign each point to a nonconstant projected component
containing it, passing through constant components if needed.
By \cite[Lemma 6.3]{T}, a rational image curve carrying \(r\ge1\)
of the points has anticanonical degree at least \(2r\), with equality
only in the smooth locus. Summing and using ampleness of \(-K_M\)
and total degree \(2k\) forces equality for each such component,
multiplicity one, and no other nonconstant projected component.
No exceptional curve can attach, because all the images avoid the
singular locus.

All components upstairs are free or constant. By successively removing
leaves of the tree, global generation on each component implies
\(H^1(C,u^*T_Y)=0\) for the whole map \(u:C\to Y\).
The nodal boundary has positive codimension in this unobstructed locus,
whose marked dimension is \(3k\). It cannot meet \(k\) very general
points. The remaining maps count nonnegatively by generic smoothness
of evaluation, for every lift. This proves the claimed positivity,
strengthening the use of \cite[Proposition 6.8]{T} to numerical degrees.
\end{proof}

\section{Proof of the main theorem}\label{sec:finish}
We use the threefold minimal model program, resolution of indeterminacy
away from the locus of regularity, and the standard properties of rational
connectedness over \(\C\) \cite{KM,Kol}. In particular rational connectedness
passes to smooth projective birational models and dominant images. Smooth
rationally connected surfaces are rational.

\begin{lemma}\label{good}
Every smooth projective rationally connected threefold has a smooth
projective birational model with \(\mathcal P\).
\end{lemma}
\begin{proof}
The threefold minimal model program terminates with a Mori fiber space,
since the canonical class is not pseudoeffective. The three possibilities
are those in \cite[Theorem 1.10 and preceding discussion]{T}.
For a point base apply \cref{fano}. For a curve base the
base is \(\PP^1\), so apply \cref{dp}. For a surface base,
take a birational map from the rational base to \(\PP^2\) and resolve
the composite rational map on a smooth model. Its general fiber is
a smooth rational curve, so \cref{plane} applies.
\end{proof}

\begin{proof}[Proof of \cref{main}]
If every required integral invariant vanished, \eqref{zero} would hold.
In the case of \cref{rank}, \cref{weak} transports a
constant isotropic ideal containing the point to the model of
\cref{good}. This contradicts \(\mathcal P\).

Suppose, then, that \cref{gcase} holds. We keep the divisor
\(g\) and the ideal \(I_g\) on \(X\). If a sequence of smooth blowups
has the pullback of \(g\) restricting to zero on each successive center,
the pullback of every element of \(I_g\) does too. \cref{transport}
transports the original ideal at each step. It remains isotropic, since
pullback preserves the pairing, and contains the new point class.
We will reach a model with \(\mathcal P\) by just such blowups.

\smallskip
\noindent\emph{A quotient of positive dimension.}
Choose a covering component of minimal free curves as in
\cref{minimal}, and let \(\cV\) be its Chow closure.
Its general member is annihilated by \(g\).
The same holds for each irreducible component of every cycle in \(\cV\).
Indeed a special cycle is the image of a limit in the proper stable-map
space. Choose a complete parameter curve through a lift of the special
point with general point in the original family. After finite base change
one has a family of stable maps. Its total curve is a surface, integral
by flatness and integrality of the generic fiber. Resolve this surface
and denote the map to \(X\) by \(h:T\to X\), the general fiber by \(F\).
Then
\[
             (h^*g)^2=(h^*g)\cdot F=F^2=0 .
\]
Since \(F\) is numerically nonzero, the Hodge index theorem gives
\(h^*g\equiv\lambda F\). Each irreducible component of the special cycle is dominated
by a vertical curve on \(T\), proving the assertion.

Use the quotient by chains of cycles in \(\cV\), as in
\cite[Definition 2.7, Theorem 3.8, Proposition 4.3 and Corollary 4.4]{ACO}.
It is represented over dense opens by a proper morphism
\(X^0\to B^0\) with connected fibers equal to the equivalence classes.
If the base were a point, all numerical curve classes would be spanned
by components of cycles of \(\cV\). This would give \(g=0\), a
contradiction. Hence its dimension is one or two. General fibers are
rationally connected. In fact a cycle meeting such a fiber lies entirely in it. The component through a point of the fiber has a dense open subset in
the equivalence class, and the fiber is closed in \(X\) by properness.
Connectedness propagates this to every component. Chains thus give
rational chain connectedness in a smooth general fiber.

Choose a projective base \(B=\PP^1\) or \(\PP^2\) by birationality,
shrinking the open base if necessary. Write
\(p_1:\Gamma\to X\), \(p_2:\Gamma\to B\) for the projections of the
closed graph. Over \(B^0\) the graph of \(X^0\to B^0\) is already closed
in \(X\times B^0\) by properness. In particular there are no extra
branches over this open. At an indeterminacy point the fiber of \(p_1\)
has positive dimension, since a proper birational map finite near a
point of a normal target is an isomorphism there.

\smallskip
\noindent\emph{Surface base.}
For each indeterminacy curve \(Z\subset X\) a surface \(W_Z\subset
p_1^{-1}(Z)\) dominates \(Z\). Its image in the plane misses \(B^0\)
and has dimension at least one. Thus \(W_Z=Z\times R\) for a curve \(R\).
The two-dimensional fibers of \(p_2\) occur at only finitely many
points, since otherwise a proper closed subset of the integral threefold
\(\Gamma\) would have dimension three. Take a general line avoiding
these points and meeting \(R\). The reduced inverse image is an integral
surface. Indeed each component has dimension two and dominates the line,
and the general fiber is integral.

On its resolution the pullback of \(g\) again has square zero and degree
zero on the general fiber. Indeed a general fiber is an integral curve. A member
of the chosen covering family through a general point of that fiber
is contained in it and thus has the same support. A vertical curve
dominates \(Z\times\{r\}\) for \(r\) in the intersection of the line
and \(R\). The same Hodge index argument gives \(g\cdot Z=0\).
Resolve the map to the plane by smooth blowups supported over the
indeterminacy locus. The image of each center in \(X\) is a point or
one of these curves, so the pullback of \(g\) restricts to zero in
cohomology by the projection formula. \cref{plane} now
contradicts the transported ideal.

\smallskip
\noindent\emph{Curve base.}
The map to \(\PP^1\) is regular, since a positive-dimensional graph
fiber over an indeterminacy point would project onto the whole base.
Write \(F\) for the fiber divisor. It is nef and has degree zero on
the general cycle of \(\cV\), hence also on every component of every
limit. Take a smooth irreducible complete intersection curve \(C\)
dominating the base. By \cite[Proposition 4.3]{ACO}, \(C\) together
with those cycle components spans the numerical curve space. Therefore
\begin{equation}\label{fiber}
                       g=\frac{g\cdot C}{F\cdot C}F
                       \quad\text{in }H^2(X,\Q).
\end{equation}
This permits arbitrary smooth centers in special fibers.

Run the threefold minimal model program over \(\PP^1\). The general
fiber is a rational surface, so its canonical class is not pseudoeffective
and the output is a Mori fiber space \(M\to B'\) over \(\PP^1\).
All flips are supported over finitely many base points, since their
exceptional loci consist of contracted curves. Divisorial contractions
are morphisms. The resulting rational map \(X\dashrightarrow M\)
is thus regular on the inverse image of a dense base open, even when
it contracts curves on the generic surface. Terminal threefold
singularities are isolated.

If \(\dim B'=2\), the normal surface \(B'\) is rational. A birational
map \(B'\dashrightarrow\PP^2\) is undefined at most at finitely many
points. The composite from \(X\) is regular over a dense open of
\(\PP^1\). Resolve it by smooth blowups over the remaining fibers and
apply \cref{plane}. If \(\dim B'=1\), then \(B'\to\PP^1\)
has degree one by connectedness of the original general fiber.
Take a resolution \(Y\to M\) isomorphic over the smooth locus.
The map \(X\dashrightarrow Y\) is still regular over a dense base
open. Resolve it by smooth blowups over the complementary fibers to
obtain a smooth projective \(W'\) with a birational morphism to \(Y\).
Apply \cref{dp} to \(W'\).

In either case the centers used to resolve the map are vertical over
\(\PP^1\). Equation~\eqref{fiber} gives zero restriction of the pullback
of \(g\) to every such center. We have therefore reached a model with
\(\mathcal P\) whose point class has square zero in the even big quantum
product. The equivalence following \eqref{zero}, applied to that
model, gives the required contradiction.
\end{proof}

\begin{remark}
The proof uses dimension three both in the equality
\(\dim V=2+2b_2\) of \cref{maxiso} and in the list of Mori fiber
spaces. The argument makes no assertion about the general case of
\cref{q:main} in higher dimensions.
\end{remark}

\end{document}